\PassOptionsToPackage{hypertexnames=false}{hyperref}
\documentclass[pdflatex,sn-mathphys-ay]{sn-jnl}
\usepackage[T1]{fontenc}
\usepackage[utf8]{inputenc}
\usepackage{textcomp,microtype,xcolor}
\usepackage{amsmath,amssymb,amsthm,mathtools}
\usepackage{booktabs,array,graphicx,enumitem,needspace}
\usepackage{algorithm,algpseudocode}
\usepackage{placeins}
\hypersetup{hidelinks}
\setcitestyle{authoryear,round,aysep={},citesep={;}}
\usepackage{bookmark}
\theoremstyle{thmstyleone}
\newtheorem{theorem}{Theorem}[section]
\newtheorem{lemma}[theorem]{Lemma}
\newtheorem{proposition}[theorem]{Proposition}
\newtheorem{corollary}[theorem]{Corollary}
\theoremstyle{thmstylethree}
\newtheorem{definition}[theorem]{Definition}
\theoremstyle{thmstyletwo}
\newtheorem{example}[theorem]{Example}
\newcommand{\R}{\mathbb R}\newcommand{\N}{\mathbb N}
\newcommand{\Sym}{\mathfrak S}\newcommand{\F}{\mathcal F}
\newcommand{\ind}{\mathbf1}
\DeclareMathOperator{\diam}{diam}\DeclareMathOperator{\id}{id}
\setlist{nosep}\allowdisplaybreaks[1]
\hypersetup{pdftitle={Connectivity and graph diameters of univariate tropical classification fans},pdfauthor={Zhenyu Xu and Tingbin Cao}}

\begin{document}
	\title{Connectivity and graph diameters of univariate tropical classification fans}
	\author[1]{\fnm{Zhenyu} \sur{Xu}}\email{xuzy0852@163.com}
	\author*[1]{\fnm{Tingbin} \sur{Cao}}\email{tbcao@ncu.edu.cn}
	\affil[1]{\orgdiv{School of Mathematics and Computer Sciences}, \orgname{Nanchang University}, \orgaddress{\city{Nanchang}, \postcode{330031}, \state{Jiangxi}, \country{China}}}
	
	\abstract{We study facet-adjacency graphs of perfect-classification cones for differences of two univariate max-affine functions with freely varying, indexed terms. Label runs characterize strict feasibility and connected components and give a Cartesian-product decomposition into run-word graphs. For a class with $r$ runs and $q>r$ terms, an exact cycle formula gives the distance between whole-run assignments even when paths may split runs. When $q=r+1$, the run-word graph is a nonuniform double-path expansion of the permutation star graph, whose diameter can exceed the whole-run maximum by an unbounded additive amount and approach twice that maximum. A joint analysis of four endpoint distances reduces the diameter to two extremal families for $r\geq4$. A path-matching reduction and a five-state dynamic program compute the diameter and a compressed diametral pair of a graph with at least $(r+1)!$ vertices from the $r$ run lengths in $O(r\log(r+1))$ integer operations, or $O(r)$ for sorted input, with polynomial bit complexity.}

	\maketitle

	\section{Introduction}\label{sec:intro}
	
	Continuous piecewise-affine functions arise in optimization, tropical geometry, and classification~\citep{maclagan2015,develin2004}. They admit representations as differences of two max-affine functions~\citep{melzer1986,kripfganz1987}. For fixed labeled samples, the maximizing indices partition coefficient space into polyhedral cones. The facet-adjacency graph of the correctly classifying cones is a reconfiguration graph~\citep{heuvel2013,nishimura2018}, and its distances count the fewest facet crossings between parameter regions. Other geometric reconfiguration graphs use rotations to define distances and diameters on graph associahedra~\citep{cardinal2022,cardinal2024}.

	Tropical arrangements encode extremal-index patterns~\citep{ardila2009,dochtermann2012}; tropical rational representations and decomposition polyhedra describe fixed piecewise-affine functions~\citep{tran2024,brandenburg2026}. \citet[Sections~5--6]{brandenburg2024} used activation polytopes to study classification fans. Their proof of Theorem~6.11 exhibits two strongly connected components for four collinear samples with labels $(+,-,-,+)$. On the line, a term that uniquely wins at two samples wins at every sample between them. The maximal consecutive blocks of equally labeled samples, called \emph{label runs}, thus govern the univariate problem.

	For a class with $r$ label runs and $q>r$ terms, whole-run assignments injectively assign indices to runs. Replacing one assigned index by an unused one gives the arrangement graph~\citep{day1992,chiang1998,cheng2013}. When $q=r+1$, recording the unused index identifies these exchanges with star transpositions. Star-graph distances, shortest factorizations, and cost-constrained transpositions provide the metric background~\citep{akers1989,pak1999,irving2009,farnoud2012}.

	Replacing the winner on run $i$ takes $L_i$ single-sample changes, where $L_i$ is the run length. Can intermediate split runs shorten the distance between whole-run assignments? How large can the distance be when the endpoints themselves may split? With one surplus term, each star edge of type $i$ expands to two internally disjoint paths of length $L_i$ when $L_i>1$, a nonuniform instance of parallel-path subdivision~\citep{zeng2021}. For points on distinct edges, continuous-network models express distance through four choices of endpoints~\citep{chen1982,bose2013,garijo2023,cabello2025}. Here the offsets are integers, and the cycle structure of a common relative permutation constrains the four endpoint distances jointly.

	\begin{enumerate}
		\item We characterize strict feasibility and connected components and identify the facet-adjacency graph as the Cartesian product of two run-word graphs.
		\item For every $q>r$, each dependency cycle forces an extra replacement cost in the full graph, giving the exact whole-run distance (Theorem~\ref{thm:normaldistance}).
		\item For $q=r+1$, the joint endpoint analysis gives the full diameter and reduces it to two extremal families for $r\ge4$ (Theorems~\ref{thm:fourfamilies} and~\ref{thm:sorted}).
		\item A path-matching reduction and a five-state dynamic program compute the exact diameter and a compressed diametral pair in $O(r\log(r+1))$ integer operations (Theorem~\ref{thm:main}).
	\end{enumerate}

	\section{Classification model and facet-adjacency graph}\label{sec:prelim}
	We use max-convention tropical functions~\citep{brandenburg2024} and standard fan terminology~\citep{ziegler1995}. Write $\N=\{1,2,\ldots\}$ and $[q]=\{1,\ldots,q\}$. Write $\Sym_A$ for the group of all permutations of a finite set $A$ and $\Sym_q$ for the permutation group on $q$ symbols. Denote the identity by $\id$ and the indicator of a condition $\mathcal P$ by $\ind_{\mathcal P}$.
	
	Fix real samples $x_1<\cdots<x_M$ and labels $y_k\in\{-1,+1\}$, with both signs occurring. For given positive integers $n,m$, let
	\[
	\theta=\bigl((s_i,a_i)_{i=1}^{n},(t_j,b_j)_{j=1}^{m}\bigr)
	\in\R^{2(n+m)}
	\]
	be the vector of slopes and intercepts. For each $\theta$, define
	\begin{equation}\label{eq:model}
		\begin{aligned}
			p_i^\theta(x)&=s_i x+a_i, &
			q_j^\theta(x)&=t_j x+b_j,\\
			g_\theta(x)&=\max_{i\in[n]}p_i^\theta(x), &
			h_\theta(x)&=\max_{j\in[m]}q_j^\theta(x).
		\end{aligned}
	\end{equation}
	The coefficients vary freely, and the term indices are part of the parameterization. Duplicate terms, inactive terms, and ties within a class are allowed. For the fixed labeled samples, the strict perfect-classification set is
	\begin{equation}\label{eq:strict}
		\F^\circ_{n,m}
		=\left\{\theta\in\R^{2(n+m)} :
		y_k\bigl(g_\theta(x_k)-h_\theta(x_k)\bigr)>0
		\quad\forall k\in[M]\right\}.
	\end{equation}

	A \emph{label run} is a maximal consecutive interval of samples with the same label. Let $r_+,r_-$ be the numbers of runs, $M_+,M_-$ the numbers of samples, and $L_+,L_-$ the ordered vectors of run lengths of the two classes.
	
	Index all terms together by setting $\ell_i^\theta=p_i^\theta$ for $i\in[n]$ and $\ell_{n+j}^\theta=q_j^\theta$ for $j\in[m]$. An \emph{activation word} $\alpha\in[n+m]^M$ prescribes the index of the unique maximizing term at each sample. Its open cone and closure are
	\begin{equation}\label{eq:cone}
		\begin{aligned}
			C^\circ_\alpha
			&=\bigl\{\theta\in\R^{2(n+m)} :
			\ell_{\alpha_k}^\theta(x_k)>\ell_b^\theta(x_k)
			\quad\forall k\in[M],\ b\in[n+m]\setminus\{\alpha_k\}\bigr\},\\
			C_\alpha&=\overline{C^\circ_\alpha}.
		\end{aligned}
	\end{equation}
	The activation polytope is the Minkowski sum of the sample simplices~\citep[Definition~5.6]{brandenburg2024}. Its normal fan is the common refinement of their normal fans~\citep{gritzmann1993}. We use nonempty $C^\circ_\alpha$ and omit the superscript $\theta$ on terms when unambiguous. A word is \emph{correct} when its winners have the prescribed classes. The \emph{perfect-classification fan} $\Sigma^{\mathrm{perf}}$ consists of the correct closed cones and their faces. Generic perturbation within the open strict set makes every winner unique. There are finitely many words, so $|\Sigma^{\mathrm{perf}}|=\overline{\F^\circ_{n,m}}$. The weak inequalities $y_k(g_\theta(x_k)-h_\theta(x_k))\ge0$ can admit additional boundary strata~\citep[Definition~6.8]{brandenburg2024}. Within $\F^\circ_{n,m}$, ties among maximizers occur only within the winning class.

	Let $G$ have the correct full-dimensional cones as vertices, adjacent when they share a face of dimension $2(n+m)-1$. The distance $d(u,v)$ counts the fewest edges between $u$ and $v$ and equals $+\infty$ across components. The diameter of a component is its maximum distance.

	\begin{definition}\label{def:wordgraph}
		For $L=(L_1,\ldots,L_r)\in\N^r$ with positive entries, put $S=\sum_iL_i$. For $q\in\N$, the graph $H_L(q)$ has words on $q$ indices, grouped into $r$ consecutive runs of lengths $L_i$, as vertices. An index may occur in at most one run, and its occurrences there must be contiguous. Two vertices are adjacent if they differ at one sample. A \emph{whole-run vertex} uses exactly one index in each run; it is represented by an injection $a:[r]\to[q]$.
	\end{definition}
	Run boundaries remain distinct after suppressing samples of the opposite class. The Cartesian product $X\square Y$ of graphs~\citep{hammack2011} has vertices $(x,y)\in V(X)\times V(Y)$, adjacent when exactly one coordinate changes along an edge.

	\paragraph{Running example.}
	Take the ordered labels $+++\,--\,++++\,--\,+$. The positive runs have lengths $(3,4,1)$ and the negative runs have lengths $(2,2)$. With four positive terms and two negative terms, the run-word factors in Theorem~\ref{thm:facets} are $H_{(3,4,1)}(4)$ and $H_{(2,2)}(2)$.

	\section{Feasibility, facet adjacency, and connectivity}\label{sec:connectivity}
	\subsection{Feasibility}
	
	\begin{lemma}[Interval obstruction]\label{lem:interval}
		Fix $\theta\in\F^\circ_{n,m}$. A positive term $p_i^\theta$ cannot exceed $h_\theta$ at samples belonging to two different positive runs. The symmetric assertion holds for negative terms.
	\end{lemma}
	\begin{proof}
		The function $x\mapsto p_i^\theta(x)-h_\theta(x)$ is concave, so its strict positive set is an interval. If it contained samples from different positive runs, it would contain an intervening negative sample, contradicting strict classification.
	\end{proof}
	
	\begin{theorem}[Feasibility]\label{thm:feasibility}
		The set $\F^\circ_{n,m}$ is nonempty if and only if $n\ge r_+$ and $m\ge r_-$.
	\end{theorem}
	\begin{proof}
		Each run requires a term of its class that exceeds the opposite envelope at one of its samples. Lemma~\ref{lem:interval} makes these terms distinct, proving necessity. For sufficiency, order all label runs from left to right and assign a distinct index of the required class to each run. Write $c_1,\ldots,c_s$ for these indices in sample order. Choose breakpoints $\xi_1<\cdots<\xi_{s-1}$ strictly between successive runs and set the slope of $\ell_{c_j}$ to $j$. Starting from an arbitrary intercept $\beta_1$, define
		\[ \beta_{j+1}=\beta_j-\xi_j \qquad (1\le j<s). \]
		For $\xi_{j-1}<x<\xi_j$, with $\xi_0=-\infty,\xi_s=+\infty$,
		\[
		\ell_{c_j}(x)-\ell_{c_k}(x)=
		\begin{cases}
			\sum_{h=k}^{j-1}(x-\xi_h),&k<j,\\
			\sum_{h=j}^{k-1}(\xi_h-x),&k>j.
		\end{cases}
		\]
		Both expressions are positive. Thus $\ell_{c_j}$ uniquely wins at the samples of its run. Assign every remaining term a constant below this envelope on all samples. The winner has the prescribed class everywhere.
	\end{proof}

	\subsection{Activation words and connected components}\label{sec:adjacency}
	
	\begin{lemma}[Realizable words]\label{lem:words}
		An activation word is realizable if and only if each index occupies a single contiguous block. Every realizable word defines a full-dimensional cone. Realizability depends only on the sample order.
	\end{lemma}
	\begin{proof}
		If an index $a$ wins at samples $x_u,x_w$ with $u<v<w$, while a different index $b$ wins at $x_v$, then the affine function $\ell_a-\ell_b$ is positive at both outer samples and negative at the middle one. This is impossible. Conversely, order the distinct blocks, give their terms increasing slopes, and place successive intersections in the sample gaps between blocks, as in Theorem~\ref{thm:feasibility}. Lower all unused terms. All inequalities are strict at this parameter point, so the cone has full dimension.
	\end{proof}
	
	\begin{theorem}[Facet correspondence]\label{thm:facets}
		Two distinct correct full-dimensional cones share a codimension-one face if and only if their words differ at exactly one sample. Consequently,
		\begin{equation}\label{eq:product}
			G\cong H_{L_+}(n)\mathbin{\square}H_{L_-}(m).
		\end{equation}
	\end{theorem}
	\begin{proof}
		Let the words differ only at sample $x_k$, where their winning indices are $a$ and $b$. These indices have the same class. Delete that sample from both words. If $a$ or $b$ still appears, its block must be adjacent to the deleted position on the appropriate side: otherwise one of the two original words repeats an index after a different block. Neither index can occupy both sides. Insert the two indices at $x_k$ in the order consistent with these adjacent blocks; if neither appears elsewhere, either order works.
		
		Give the resulting ordered blocks strictly increasing slopes. Put the intersection between the $a$ and $b$ lines at $x_k$, and all other successive intersections in their corresponding sample gaps. Lower unused terms. At the constructed point only $a,b$ are tied for the maximum at $x_k$; at all other samples the prescribed maximizer is unique. All opposite-class inequalities are strict.
		
		Write $d=2(n+m)$. The tie at $x_k$ is the linear equation $\ell_a^\theta(x_k)=\ell_b^\theta(x_k)$ in $\theta$. Its hyperplane has nonzero normal
		\begin{equation}\label{eq:normal}
			\nu_{k,a,b}=(e_a-e_b)\otimes(x_k,1).
		\end{equation}
		Here $e_a$ is the $a$th standard basis vector of $\R^{n+m}$, and $\otimes$ is the tensor product in the termwise coefficient ordering of $\theta$. At the constructed point, every other defining inequality is strict. The intersection of the two closed cones therefore contains a relatively open neighborhood in this hyperplane, has dimension $d-1$, and is a common face. Small perturbations to either side enter the two open cones.
		
		Conversely, changing a winner from $a$ to $b$ at sample $x_k$ forces the equality with normal \eqref{eq:normal} throughout the intersection. Normals associated with different samples are not proportional: proportionality of the nonzero pure tensors would force $(x_k,1)$ and $(x_l,1)$ to be proportional, and hence $x_k=x_l$. At a fixed sample, different unordered pairs also give nonproportional normals. Thus two different winner changes impose at least two independent linear equalities and cannot define a facet. The two words must differ at exactly one sample.
		
		Finally, Lemma~\ref{lem:words} splits a correct word into independent positive and negative run words. Since a facet move changes a single same-class sample, the edge relation is exactly the Cartesian product in \eqref{eq:product}.
	\end{proof}

	\begin{proposition}[Maximal-cone count]\label{prop:count}
		The number of correct full-dimensional cones is
		\begin{equation}\label{eq:count}
			\left[\sum_{k=r_+}^{\min(n,M_+)}(n)_k\binom{M_+-r_+}{k-r_+}\right]
			\left[\sum_{l=r_-}^{\min(m,M_-)}(m)_l\binom{M_--r_-}{l-r_-}\right],
		\end{equation}
		where $(q)_k=q!/(q-k)!$ and an empty sum is zero.
	\end{proposition}
	\begin{proof}
		Choose $k-r_+$ of the $M_+-r_+$ within-run gaps and assign distinct indices to the resulting $k$ ordered blocks in $(n)_k$ ways. The negative count is independent; multiply the two counts and use Lemma~\ref{lem:words}.
	\end{proof}
	\begin{lemma}[Run-word graph components]\label{lem:runcomponents}
		For $q\ge r$, the graph $H_L(q)$ consists of $r!$ isolated vertices if $q=r$, and is connected if $q>r$.
	\end{lemma}
	\begin{proof}
		Each run uses at least one index, and an index cannot appear in two runs. When $q=r$, every run uses exactly one index. There are $r!$ such assignments, and changing one sample cannot preserve their distinctness.
		
		Suppose $q>r$. Within any split run, move a boundary between adjacent index blocks one sample at a time until one block disappears. Repeating this operation connects every vertex to a whole-run vertex. At a whole-run vertex, an unused index can replace the index of run $i$ by shifting a boundary across its $L_i$ samples; the formerly assigned index then becomes unused. To reach a prescribed injection, first process any mismatched run whose target index is unused. When the remaining target indices are cyclically occupied, move one run to a spare index and process the cycle in the resulting order. Hence $H_L(q)$ is connected.
	\end{proof}
	
	\begin{lemma}[Graph and parameter components]\label{lem:componentbridge}
		The connected components of the strict classification set $\F^\circ_{n,m}$ correspond to the connected components of $G$. Each component of $\F^\circ_{n,m}$ is polygonally path connected.
	\end{lemma}
	\begin{proof}
		Every nonempty $C^\circ_\alpha$ is convex. The strict facet point constructed in Theorem~\ref{thm:facets} lies in $\F^\circ_{n,m}$, so adjacent cones are connected by a two-segment path through that point. Thus every graph component lies in one parameter-space component.
		
		Conversely, an open connected subset of Euclidean space is polygonally path connected. Distinct winner-change hyperplanes have nonproportional normals by~\eqref{eq:normal}, so their pairwise intersections have codimension at least two. Choose the two endpoints in the interiors of their respective cones and off all tie hyperplanes. A polygonal path in $\F^\circ_{n,m}$ joining them has positive distance from the complement by compactness. Subdivide the segments once, then perturb the interior vertices within this clearance to keep the path strict. Since there are finitely many hyperplanes, a generic perturbation avoids all their codimension-at-least-two intersections and keeps each segment transverse to the hyperplanes it meets. A transverse crossing at which the winning index changes changes it at a single sample. The adjacent words therefore give an edge of $G$ by Theorem~\ref{thm:facets}. A point with ties within the winning class can be joined to a nearby generic point in the same strict set. The component correspondence follows.
	\end{proof}
	
	\begin{theorem}[Connected components]\label{thm:components}
		Write $b_0(X)$ for the number of connected components of a topological space $X$. For $q\ge r\ge1$, put
		\[
		\beta(r,q)=\begin{cases}r!,&q=r,\\1,&q>r.\end{cases}
		\]
		If $n\ge r_+$ and $m\ge r_-$, then
		\begin{equation}\label{eq:components}
			b_0(\F^\circ_{n,m})=\beta(r_+,n)\beta(r_-,m).
		\end{equation}
		Every component is polygonally path connected. If either capacity inequality fails, the strict classification set is empty. When both capacities are minimal, every component is an open convex polyhedral cone. In the feasible range, the quotient $\F^\circ_{n,m}/(\Sym_n\times\Sym_m)$ is path connected.
	\end{theorem}
	\begin{proof}
		Theorem~\ref{thm:feasibility} gives the feasible range. The Cartesian product~\eqref{eq:product}, Lemma~\ref{lem:runcomponents}, and Lemma~\ref{lem:componentbridge} give~\eqref{eq:components} and polygonal connectivity.
		
		If $n=r_+$ and $m=r_-$, each term witnessing a run is uniquely assigned to that run by Lemma~\ref{lem:interval}. For a fixed pair of assignments $\rho_+,\rho_-$, the corresponding component is
		\begin{equation}\label{eq:assignmentcone}
			\left\{\theta\in\R^{2(n+m)}:
			\begin{array}{ll}
				p_{\rho_+(R)}^\theta(x_k)>q_j^\theta(x_k)&(x_k\in R,\ j\in[m]),\\
				q_{\rho_-(T)}^\theta(x_k)>p_i^\theta(x_k)&(x_k\in T,\ i\in[n]).
			\end{array}\right\}.
		\end{equation}
		These are strict linear inequalities in $\theta$, so the component is an open convex polyhedral cone.
		
		Same-class permutations act transitively on the component labels. The image of one component under the quotient map is the whole quotient, which is therefore path connected.
	\end{proof}
	
	\subsection{Double-path expansion of the permutation star graph}
	For $q=r+1$, the whole-run exchange graph is $A_{r+1,r}$. Recording the unused index at position $0$ identifies it with the star Cayley graph on $\Sym_{\{0,\ldots,r\}}$, generated by $\tau_i=(0\ i)$.

	\begin{theorem}[Double-path expansion]\label{thm:expansion}
		For $q=r+1$, the full graph $H_L(r+1)$ is obtained from $A_{r+1,r}$ as follows. A base edge changing run $i$ is kept as a single edge if $L_i=1$. If $L_i\ge2$, it is replaced by two internally disjoint paths, each of length $L_i$. Internal vertices belonging to different base edges are also disjoint.
	\end{theorem}
	\begin{proof}
		Each run uses at least one index. With only $r+1$ indices, a vertex is either a whole-run vertex or has exactly one run split into two nonempty blocks. If the split run is $i$, with endpoint indices $a,b$, its words have the forms
		\[
		a^k b^{L_i-k}\quad\hbox{or}\quad b^k a^{L_i-k},\qquad 1\le k<L_i.
		\]
		The other runs are constant. All indices are in use, so a single-sample change in another run would reuse an index across runs. In the split run a legal move can only shift its existing block boundary by one position. Thus each split vertex has degree two and belongs to exactly one of the two displayed paths. These exhaust the vertices. At a whole-run vertex, a legal change introduces the unused index at an end of a run; for a singleton run the two choices coincide. This exhausts the edges as well.
	\end{proof}
	
\begin{figure}[t]
		\centering
		\includegraphics[width=\linewidth]{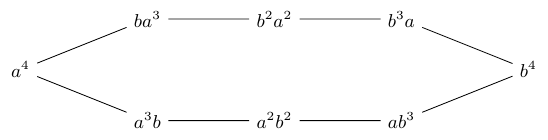}
		\caption{Expansion of a base edge of type $i$ when $L_i=4$. The two paths correspond to changing samples from the left or from the right. Both have length four, and every internal vertex has degree two}\label{fig:expansion}
	\end{figure}

	Figure~\ref{fig:expansion} illustrates the two paths over a base edge.
	
	\begin{corollary}\label{cor:graphcount}
		For $S=\sum_iL_i$,
		\[
		\begin{aligned}
			|V(H_L(r+1))|&=(r+1)!(1+S-r),\\
			|E(H_L(r+1))|&=\frac{(r+1)!}{2}\sum_{i=1}^r
			\begin{cases}1,&L_i=1,\\2L_i,&L_i\ge2.\end{cases}
		\end{aligned}
		\]
	\end{corollary}
	\begin{proof}
		There are $(r+1)!$ base vertices and $(r+1)!/2$ edges of each type $i$, each adding $2(L_i-1)$ internal vertices and contributing $1$ or $2L_i$ edges.
	\end{proof}
	
	\section{Exact distances in run-word graphs}\label{sec:distance}
	Cycle descriptions of distances in permutation star graphs and their generalizations appear in~\citep{cheng2010}. With one surplus term, whole-run replacement is a star transposition with a cost on the run position, as in the cost-constrained model of \citet[Section~V-C]{farnoud2012}. We compute distances in the full single-sample reconfiguration graph for every $q>r$, including paths through split runs.

	\begin{theorem}[Whole-run distance]\label{thm:normaldistance}
		Let $q>r$, and let $a,b:[r]\to[q]$ be injections. Set $J=\{i:a_i\ne b_i\}$. On $J$, draw a directed edge $i\to j$ whenever $b_i=a_j$, and let $\mathcal C(a,b)$ be its directed cycles. Then the distance in the full graph $H_L(q)$ is
		\begin{equation}\label{eq:normaldistance}
			D(a,b)=\sum_{i\in J}L_i+
			\sum_{C\in\mathcal C(a,b)}\min_{i\in C}L_i.
		\end{equation}
	\end{theorem}
	\begin{proof}
		Every sample of a changed run must change at least once. Injectivity makes every dependency component a directed chain or cycle, with an isolated run counted as a chain. A target of a changed run cannot be the index of a fixed run. For the extra contribution from a cycle, take any valid single-sample path. Consider the first original index $a_i$ in that cycle to disappear completely from its original run. The target $b_i=a_j$ remains in run $j$ until at least this event. The event changes a sample of run $i$ alone, so $a_j$ is still in run $j$ afterward and is unavailable in run $i$. At this event all $L_i$ samples have left their initial index and none has reached its final index; all must change again. This forces at least $L_i\ge\min_{j\in C}L_j$ extra changes. Distinct cycles involve disjoint runs, so the bounds add.
		
		For the upper bound, an unused index can replace the current index of a whole run in exactly $L_i$ moves by advancing from one end. The old index is then unused. Process each dependency chain from its free-target end. For a cycle, choose a shortest run, move it to an unused index, process the other runs around the cycle, and move the selected run to its target. This costs its total run length plus its shortest length. An unused index remains after each cycle, so all components of the dependency graph can be processed. This realizes \eqref{eq:normaldistance}.
	\end{proof}
	
	With one surplus term, the whole-run metric charges $L_i$ for the transposition $(0\ i)$, the cost associated with position $i$. Tree-metric transpositions charge the tree distance between positions, and weighted coloured token swapping assigns costs to tokens~\citep{farnoud2017,biniaz2022}.

	\begin{corollary}[Whole-run diameter]\label{cor:normaldiam}
		If $L_{(1)}\le\cdots\le L_{(r)}$, then for every $q>r$,
		\begin{equation}\label{eq:normaldiam}
			\max_{a,b\text{ whole-run}}D(a,b)
			=S+\sum_{j=1}^{\lfloor r/2\rfloor}L_{(r-2j+1)}.
		\end{equation}
	\end{corollary}
	\begin{proof}
		The $j$th largest cycle minimum needs at least $2j$ run lengths no smaller than itself, giving the upper bound on the sum. Pair the largest lengths, then the next largest, and so on, and swap the indices in each pair. If $r$ is odd, change the remaining run to an initially unused index. All runs change and the bound is attained.
	\end{proof}
	
	For points on two distinct edges of a continuous network, \citet[Lemma~3.7]{garijo2023} express distance as the minimum of four affine functions, one for each choice of endpoints. In the expansion below, the offsets are integers and the endpoint distances are whole-run distances. For $q=r+1$, associate a whole-run vertex $u$ with $E(u)=\{u\}$ and $\delta_u(u)=0$. For an internal vertex $u$, let $E(u)$ contain the two endpoints of its expanded path, and let $\delta_u(a)$ be the path length from $u$ to $a\in E(u)$. For instance, $a^k b^{L_i-k}$ has offsets $L_i-k$ to the all-$a$ endpoint and $k$ to the all-$b$ endpoint.
	
	\begin{theorem}[Arbitrary-vertex distance]\label{thm:alldistance}
		For $u,v\in H_L(r+1)$,
		\begin{equation}\label{eq:alldistance}
			d(u,v)=\min\left\{
			\min_{a\in E(u),b\in E(v)}[\delta_u(a)+D(a,b)+\delta_v(b)],\ 
			\Delta(u,v)\right\},
		\end{equation}
		where $\Delta(u,v)$ is the direct path distance if both vertices are internal to the same expanded path, and $+\infty$ otherwise. For valid explicit words, this formula can be evaluated in $O(S+r)$ operations and $O(r)$ auxiliary space.
	\end{theorem}
	\begin{proof}
		A path that leaves an internal vertex's expanded path must pass through one of its endpoints, since internal degrees are two. The same holds at its destination. The portion between whole-run endpoints has distance \eqref{eq:normaldistance}. The only remaining possibility is the direct route along a shared path. Every listed route is realizable, proving equality.
		
		Scan each word to find its run indices, possible split, and endpoint offsets. This takes $O(S+r)$ time. The dependency graph has in-degree and out-degree at most one, so its cycles can be found in linear time by marking visited indices. There are at most four endpoint pairs. Arrays on the $r+1$ indices use $O(r)$ auxiliary space.
	\end{proof}
	
	For unit lengths, Corollary~\ref{cor:normaldiam} recovers the classical star-graph diameter $\lfloor3r/2\rfloor$~\citep{akers1989,ganesan2013}. The sizes of the distance layers in that graph are studied in~\citep{labarre2016}. In the nonuniform expansion, one relative permutation determines the four endpoint distances that enter the diameter calculation.

	\section{Exact diameters with one surplus term}\label{sec:diameter}
	For $q=r+1$, put $w_0=0$ and $w_i=L_i$. Permutations are composed from right to left. We relabel the $r+1$ term indices by $\{0,\ldots,r\}$; $p(i)$ is the index assigned to run $i$, and right multiplication by $\tau_i=(0\ i)$ exchanges that index with $p(0)$. Its distance from the identity is
	\begin{equation}\label{eq:D}
		D(p)=\sum_{i=1}^r w_i\ind_{p(i)\ne i}
		+\sum_{\substack{C\text{ cycle of }p\\0\notin C,\ |C|\ge2}}\min_{i\in C}w_i.
	\end{equation}
	This follows from Theorem~\ref{thm:normaldistance}. We call a nontrivial cycle not containing $0$ a locked cycle.
	
	\subsection{Four endpoint distances for a pair of expanded edges}
	Relabelling term indices acts by left multiplication and preserves graph distances. Normalize the first base edge to $\id\leftrightarrow\tau_i$, where $\tau_i=(0\ i)$, and the second to $p\leftrightarrow p\tau_j$. Their endpoint distances are
	\begin{equation}\label{eq:quad}
		Q(p;i,j)=\bigl(D(p),D(\tau_i p),D(p\tau_j),D(\tau_i p\tau_j)\bigr).
	\end{equation}
	For $Q=(A,B,C,D)$ define
	\begin{equation}\label{eq:Phi}
		\Phi(Q;a,b)=\max_{\substack{0\le x\le a,\ 0\le y\le b\\x,y\in\mathbb Z}}
		\min\left\{\begin{array}{ll}
			A+x+y,&B+a-x+y,\\
			C+x+b-y,&D+a+b-x-y.
		\end{array}\right\}
	\end{equation}
	The integer coordinates $x,y$ are path distances measured from $\id$ and $p$, respectively. Branch $0$ replaces the samples of the changed run from the left, and branch $1$ from the right, starting at the specified endpoint. For a unit edge the branches coincide. Thus $(p,i,j,x,y)$ together with the two branch bits encodes a pair of vertices without writing their $S$ samples.
	
	\begin{lemma}[Edge-pair formula]\label{lem:edgepair}
		\begin{equation}\label{eq:edgepair}
			\diam H_L(r+1)=\max_{i,j\in[r]}\max_{p\in\Sym_{r+1}}
			\Phi(Q(p;i,j);L_i,L_j).
		\end{equation}
	\end{lemma}
	\begin{proof}
		Every vertex lies on an expanded edge. For two different base edges, Theorem~\ref{thm:alldistance} gives the four routes in~\eqref{eq:Phi}. On a common path a direct route can shorten the distance, so the four-route value remains an upper bound. Conversely, any candidate for distinct base edges is realized by its integer coordinates. If the base edges coincide and have length at least two, choose different parallel paths; every route then visits endpoints and the formula is exact. For a unit edge only endpoints occur, and the formula is again exact. These observations prove both inequalities.
	\end{proof}
	
	Fix $\mathcal M=\{0,i,j\}$. The core is the union of cycles meeting $\mathcal M$; the remaining cycles are external. Deleting unmarked symbols from core cycle notation gives a permutation of $\mathcal M$, called its skeleton. Each marked symbol is followed by a possibly empty string of unmarked symbols before the next mark. Let $W$ be the sum of all unmarked core weights and $E$ the contribution of the external cycles to~\eqref{eq:D}. 
	
	\begin{lemma}[Endpoint structures]\label{lem:structures}
		Endpoint reversal leaves $\Phi$ unchanged. For $i\ne j$, the skeleton can be normalized to $\id$ or $(i\ j)$. Write $a=L_i,b=L_j$ and $K=W+a+b+E$.
		\begin{enumerate}[label=(\roman*)]
			\item For skeleton $\id$, let $\sigma_i,\sigma_j$ be the strings after $i,j$, and set
			\[
			\delta_i=\begin{cases}-a,&\sigma_i=\varnothing,\\
				\min(\{a\}\cup\{w_u:u\in\sigma_i\}),&\sigma_i\ne\varnothing,
			\end{cases}
			\]
			with the analogous definition of $\delta_j$. Then
			\begin{equation}\label{eq:separableQ}
				Q=(K+\delta_i+\delta_j,K+\delta_j,K+\delta_i,K)
			\end{equation}
			and
			\begin{equation}\label{eq:separablePhi}
				\Phi=K+\left\lfloor\frac{a+\delta_i}{2}\right\rfloor
				+\left\lfloor\frac{b+\delta_j}{2}\right\rfloor.
			\end{equation}
			\item For skeleton $(i\ j)$, let $\alpha$ and $\beta$ be the minimum weights of the locked cycles containing $i,j$ in $p$ and $\tau_i p\tau_j$, respectively. Then
			\begin{equation}\label{eq:crossQ}
				\begin{aligned}
					Q&=(K+\alpha,K,K,K+\beta),\quad
					1\le\alpha,\beta\le\min(a,b),\\
					\Phi&=K+\lfloor(a+b)/2\rfloor.
				\end{aligned}
			\end{equation}
		\end{enumerate}
		For $i=j$, normalize the skeleton to $\id$ on $\{0,i\}$ and put $a=L_i$. The two strings now follow $0$ and $i$. If exactly one is nonempty, write $u$ for its minimum weight. The possibilities are
		\begin{equation}\label{eq:equaltypes}
			\Phi=\begin{cases}
				a+E,&\text{both strings empty},\\
				W+a+E+\lfloor(a+\min(a,u))/2\rfloor,
				&\text{one nonempty string, minimum }u,\\
				W+2a+E,&\text{both strings nonempty}.
			\end{cases}
		\end{equation}
	\end{lemma}
	\begin{proof}
		Replacing $p$ by $\tau_i p$ reverses the first edge, permutes $Q$ to $(B,A,D,C)$, and sends $x$ to $a-x$. Replacing $p$ by $p\tau_j$ reverses the second edge, permutes $Q$ to $(C,D,A,B)$, and sends $y$ to $b-y$. Both operations are bijections of the integer coordinate rectangle and preserve its four-route minimum. On three marked symbols their orbits are
		\[
		\{\id,\tau_i,\tau_j,\tau_i\tau_j\},\qquad
		\{(i\ j),\tau_i(i\ j)\}.
		\]
		The orbits have representatives $\id$ and $(i\ j)$. On two marks, reversal interchanges the two skeletons.
		
		Left multiplication reconnects incoming edges at $0,i$, while right multiplication reconnects outgoing edges at $0,j$. Neither cuts an internal edge of an unmarked string. Each resulting core cycle is therefore a concatenation of marks and complete strings. Every unmarked core symbol remains nonfixed, and no core string becomes an external cycle. Hence $W$ contributes to all four distances and the original external cycles contribute the same $E$.
		
		The table lists the marked symbols in each resulting cycle, with bars separating cycles.
		\begin{center}
			\small
			\begin{tabular}{@{}lcccc@{}}
				\toprule
				Skeleton of $p$ & $p$ & $\tau_i p$ & $p\tau_j$ & $\tau_i p\tau_j$\\
				\midrule
				$\id$ & $0|i|j$ & $0i|j$ & $0j|i$ & $0ij$\\
				$(i\ j)$ & $0|ij$ & $0ij$ & $0ij$ & $0|ij$\\
				\bottomrule
			\end{tabular}
		\end{center}
		For example, from $p=(0\,U)(i\,V)(j\,Z)$ one obtains $p\tau_j=(0\,Z\,j\,U)(i\,V)$. A marked singleton that stays locked retains its original following string.
		
		For the identity skeleton, the $i$ cycle contributes $a+\delta_i$ at $p$ and $p\tau_j$, while joining the $0$ cycle after left reversal contributes $a$. The analogous $j$ contributions give~\eqref{eq:separableQ}. The four-route minimum becomes
		\[
		K+\min\{\delta_i+x,a-x\}+\min\{\delta_j+y,b-y\}.
		\]
		For $-a\le\delta\le a$, the maximum of $\min\{\delta+x,a-x\}$ is $\lfloor(a+\delta)/2\rfloor$, attained at $x=\lfloor(a-\delta)/2\rfloor$. This proves~\eqref{eq:separablePhi}.
		
		For the exchange skeleton, write the marked core of $p$ as $(0\,U)(i\,V\,j\,Z)$, where $U,V,Z$ are possibly empty strings of unmarked symbols. Right multiplication by $\tau_j$ exchanges the outgoing edges at $0,j$, and left multiplication by $\tau_i$ exchanges the incoming edges at $0,i$. On the marked core this gives
		\[
		p=(0\,U)(i\,V\,j\,Z),\qquad \tau_i p\tau_j=(0\,Z)(i\,V\,j\,U).
		\]
		The locked cycles $(i\,V\,j\,Z)$ and $(i\,V\,j\,U)$ contribute the minima $\alpha$ and $\beta$, respectively. Each single reversal joins the two core cycles into the cycle containing $0$, giving~\eqref{eq:crossQ}. The middle routes sum to $2K+a+b$, giving the upper bound. Take $x=\lfloor a/2\rfloor,y=\lfloor b/2\rfloor$. The middle-route minimum attains the bound. The first route is also at least the bound, since $\alpha\ge1$ compensates the one-unit deficit when $a,b$ are both odd; the fourth route is no smaller.
		
		For equal types, let $\sigma_0,\sigma_i$ be the strings after $0,i$, and put $K'=W+a+E$. The vector is $(K'+\alpha,K',K',K'+\beta)$, where $\alpha=-a$ if $\sigma_i$ is empty and otherwise $\alpha=\min(\{a\}\cup\{w_u:u\in\sigma_i\})$; $\beta$ is defined from $\sigma_0$ in the same way. Thus each positive correction lies in $[1,a]$. If both are positive, the same midpoint coordinates give $K'+a$. If, for example, $\alpha>0,\beta=-a$, the first and fourth routes bound the value by $K'+\lfloor(a+\alpha)/2\rfloor$; $x=\lfloor(a-\alpha)/2\rfloor,y=0$ attains it. Reversal handles the other single-empty case. If both strings are empty, $W=0$ and the first and fourth routes sum to $2(E+a)$. Taking $x=0,y=a$ attains $a+E$.
	\end{proof}
	
	\begin{example}[Four endpoint routes]\label{ex:endpoints}
		Let $L=(1,2,3,4)$, $i=3$, $j=4$, and
		$p=(1\ 3)(2\ 4)$. Formula~\eqref{eq:D} gives
		\[
		D(p)=10+\min(1,3)+\min(2,4)=13,
		\qquad Q(p;3,4)=(13,12,11,10).
		\]
		With $a=3$, $b=4$, and $x=y=1$, the four routes in~\eqref{eq:Phi}
		are $13+1+1$, $12+2+1$, $11+1+3$, and $10+2+3$,
		each of length $15$. The first and fourth routes sum to $30$ for every $x,y$; hence
		their minimum is at most $15$, and $\Phi(Q;3,4)=15$. The whole-run maximum is $14$ by Corollary~\ref{cor:normaldiam}, and Theorem~\ref{thm:sorted} identifies $15$ as the full diameter.
	\end{example}
	
	\subsection{Reduction to four extremal families}
	For a multiset $R$ with increasing list $z_1,\ldots,z_n$, let
	\begin{equation}\label{eq:pairing}
		P(R)=z_{n-1}+z_{n-3}+\cdots,\qquad T(R)=\sum_{z\in R}z+P(R).
	\end{equation}
	The empty sum is zero. By the pairing argument in Corollary~\ref{cor:normaldiam}, $P(R)$ maximizes the sum of pair minima over matchings of $R$, and $T(R)$ is the maximum permutation cost on $R\cup\{0\}$. Pairing consecutive entries in decreasing order attains $P(R)$, with the smallest unpaired entry, if any, in a $0$-cycle for $T(R)$. Adding a weight preserves every previous matching. Decreasing one weight by $\delta\ge0$ affects at most one pair in each matching, so the modified list $R'$ satisfies $0\le P(R)-P(R')\le\delta$. Also, for disjoint subsets $C_t$ of size at least two,
	\[
	\sum_t\min C_t\le P(R),
	\]
	by selecting one pair from each $C_t$.

	\begin{lemma}[Remainder-cost bound]\label{lem:remainder}
		Fix one normalized endpoint skeleton and choose unmarked string representatives. Let $U$ be the set of all other unmarked core symbols and $X$ the set of external symbols, including external fixed points. Put
		\[
		R=(w_z)_{z\in U\mathbin{\dot\cup}X},
		\]
		viewed as an indexed multiset, and write $W_{\rm rem}=\sum_{u\in U}w_u$. With $E$ the contribution of the external cycles to~\eqref{eq:D},
		\begin{equation}\label{eq:remainderbound}
			W_{\rm rem}+E\le \sum_{\rho\in R}\rho+P(R)=T(R).
		\end{equation}
		The set of representatives may be empty.
	\end{lemma}
	\begin{proof}
		By~\eqref{eq:D}, $E$ is the sum of the weights of the moved symbols in $X$ and the minima of its nontrivial cycles. The moved symbols and $U$ are disjoint subsets of the remainder, so their total weight is at most $\sum_{\rho\in R}\rho$. The preceding pairing bound gives $P(R)$ as an upper bound on the cycle minima, proving~\eqref{eq:remainderbound}.
	\end{proof}
	
	For $D\subseteq[r]$, write $L\setminus D$ for the multiset obtained by deleting the indexed entries $L_i$, $i\in D$. Equal weights retain distinct indices. The same convention applies to a sorted indexed list. Define, for the available subset sizes,
	\begin{align}
		G_1&=\max_{|D|=1}P(L\setminus D),\label{eq:G1}\\
		G_3&=\max_{|D|=3}\{P(L\setminus D)+\max_{i\in D}L_i\},\label{eq:G3}\\
		G_k&=\max_{|D|=k}\left\{P(L\setminus D)+\left\lfloor\frac{\sum_{i\in D}L_i}{2}\right\rfloor\right\},
		\qquad k=2,4.\label{eq:G24}
	\end{align}
	
	\begin{theorem}[Four-family formula]\label{thm:fourfamilies}
		\begin{equation}\label{eq:fourfamilies}
			\diam H_L(r+1)=S+\max_{1\le k\le\min(4,r)}G_k.
		\end{equation}
	\end{theorem}
	\begin{proof}
		For the upper bound, Lemma~\ref{lem:structures} reduces distinct edge types to two endpoint skeletons and equal types to one. Each correction depends on at most two nonempty strings. Table~\ref{tab:families} lists every resulting case and the corresponding extremal family.
		
		\begin{table}[!htb]
			\centering\small
			\caption{Upper-bound families for normalized edge pairs. For distinct types, the count concerns the strings after $i,j$; for equal types, those after $0,i$.}\label{tab:families}
			\begin{tabular}{@{}llcc@{}}
				\toprule
				Types & Skeleton & Nonempty strings & Bound on $\Phi-S$\\
				\midrule
				Distinct & Identity & $0$ & $G_1$\\
				Distinct & Identity & $1$ & $G_2$\\
				Distinct & Identity & $2$ & $G_4$\\
				Distinct & $(i\ j)$ & Any & $G_2$\\
				Equal & Identity & $0$ & $G_1$\\
				Equal & Identity & $1$ & $G_2$\\
				Equal & Identity & $2$ & $G_3$\\
				\bottomrule
			\end{tabular}
		\end{table}
		
		For distinct types in the identity skeleton, write $a=L_i$ and $b=L_j$. Choose a minimum-weight symbol $u$ from the string after $i$ and a minimum-weight symbol $v$ from the string after $j$, whenever these strings are nonempty. Let $R$ be the indexed multiset of weights of all symbols other than $0,i,j$ and the chosen representatives. Thus $R$ contains the weights of all other unmarked core symbols and all external symbols. By Lemma~\ref{lem:remainder},
		\[
		W_{\rm rem}+E\le T(R)=\sum_{\rho\in R}\rho+P(R).
		\]
		The representative weights determine the string corrections in~\eqref{eq:separablePhi}; the same remainder bounds all four endpoint routes. Set
		\[
		f(a,c)=\left\lfloor\frac{a+\min(a,c)}2\right\rfloor.
		\]
		With zero, one, or two representatives, the resulting bounds on $\Phi-S$ are respectively
		\[
		P(R),\qquad P(R)+f(a,w_u),\qquad
		P(R)+f(a,w_u)+f(b,w_v),
		\]
		where the one-representative case is taken after $i$ by symmetry. With no representative, add one marked weight to $R$ and use monotonicity of $P$ to obtain $G_1$. With one representative, add the other marked weight $b$ to $R$ and use
		\[
		f(a,w_u)\le\left\lfloor\frac{a+w_u}2\right\rfloor
		\]
		to obtain $G_2$ with selected indices $i,u$. With two representatives, $i,j,u,v$ are distinct and
		\[
		f(a,w_u)+f(b,w_v)\le\left\lfloor\frac{a+b+w_u+w_v}{2}\right\rfloor,
		\]
		giving $G_4$. For the exchange skeleton, take $R=L\setminus\{i,j\}$. Equations~\eqref{eq:crossQ} and~\eqref{eq:remainderbound} give $\Phi-S\le P(R)+\lfloor(a+b)/2\rfloor\le G_2$.
		
		For equal types, the empty-string case gives $\Phi-S\le P(L\setminus\{i\})\le G_1$. With one nonempty string, choose its minimum-weight symbol $u$ and put $R=L\setminus\{i,u\}$. Equation~\eqref{eq:remainderbound} gives $\Phi-S\le P(R)+f(a,w_u)\le G_2$. With two nonempty strings, choose a symbol $u$ from one and $v$ from the other, and put $R=L\setminus\{i,u,v\}$. Equation~\eqref{eq:equaltypes} gives
		\[
		\Phi-S\le a+P(R)\le P(R)+\max\{a,w_u,w_v\}\le G_3.
		\]
		These cases give the upper bound in~\eqref{eq:fourfamilies}.
		
		For $G_1$, monotonicity of $P$ gives $G_1\le P(L)$. By Corollary~\ref{cor:normaldiam}, the whole-run maximum in $H_L(r+1)$ equals $S+P(L)$, so the diameter is at least $S+G_1$.

		For each available family $G_2,G_3,G_4$, fix a maximizing indexed set $D$ and put $R=L\setminus D$. Pair the remaining symbols in decreasing weight order and append the smallest leftover, if any, to the cycle containing $0$. They contribute $T(R)$ to $\Phi$. Appending the leftover preserves the two nonempty strings for $G_3$ and the locked-cycle minima for $G_4$. For $G_2$, both locked-cycle corrections remain positive.

		For $G_3$, choose the largest selected weight as $a=L_i$, denote the other selected symbols by $u,v$, and set $j=i$. Take $(0\ u)$ and $(i\ v)$ as the marked core cycles. Both strings are nonempty, so~\eqref{eq:equaltypes} gives $\Phi=S+P(R)+a=S+G_3$.
		
		For $G_4$, partition the four selected symbols into two pairs and use the larger weight of each pair as an edge type, say $(i,u)$ and $(j,v)$ with $a=L_i\ge w_u$ and $b=L_j\ge w_v$. Take the core cycles $(i\ u)$ and $(j\ v)$. The singleton strings have corrections $\delta_i=w_u$, $\delta_j=w_v$, and~\eqref{eq:separablePhi} gives
		\[
		\Phi=S+P(R)+\left\lfloor\frac{a+w_u}{2}\right\rfloor
		+\left\lfloor\frac{b+w_v}{2}\right\rfloor.
		\]
		For four integer weights $c_1,c_2,c_3,c_4$,
		\begin{equation}\label{eq:paritypairs}
			\max_{\{\{s,t\},\{u,v\}\}}
			\left(\left\lfloor\frac{c_s+c_t}{2}\right\rfloor+
			\left\lfloor\frac{c_u+c_v}{2}\right\rfloor\right)
			=\left\lfloor\frac{c_1+c_2+c_3+c_4}{2}\right\rfloor,
		\end{equation}
		where the maximum is over the three pairings of $[4]$. With an even number of odd weights, pair equal parities;
		with an odd number, each pairing has exactly one odd pair sum.
		The maximizing pairing, together with
		$x=\lfloor(a-w_u)/2\rfloor$ and $y=\lfloor(b-w_v)/2\rfloor$,
		therefore gives $\Phi=S+G_4$.
		
		For $G_2$, take the selected symbols $i,j$ in the core cycle $(i\ j)$. Equation~\eqref{eq:crossQ} gives $\Phi=S+P(R)+\lfloor(a+b)/2\rfloor=S+G_2$.
		
	\end{proof}

	\subsection{Two dominant extremal families}
	For a sorted list $z_1\le\cdots\le z_n$, define
	\begin{equation}\label{eq:gap}
		\gamma(z)=\sum_tz_t-2P(z)
		=\begin{cases}
			\sum_{j=1}^{n/2}(z_{2j}-z_{2j-1}),&n\text{ even},\\
			z_1+\sum_{j=1}^{(n-1)/2}(z_{2j+1}-z_{2j}),&n\text{ odd}.
		\end{cases}
	\end{equation}
	Set $\gamma(\varnothing)=0$. For sorted $a_1\le\cdots\le a_r$, put
	\begin{equation}\label{eq:Gamma}
		\Gamma_4=\min_{|D|=4}\gamma(a\setminus D).
	\end{equation}
	
	\begin{theorem}[Exact sorted diameter]\label{thm:sorted}
		For $r\ge4$,
		\begin{equation}\label{eq:sorteddiam}
			\diam H_L(r+1)=S+\max\left\{
			a_r+P(a_3,\ldots,a_{r-1}),\;
			\left\lfloor\frac{S-\Gamma_4}{2}\right\rfloor\right\}.
		\end{equation}
		For $r=1,2,3$, the diameters are $S$, $\lfloor3S/2\rfloor$, and $S+a_r$, respectively.
	\end{theorem}
	\begin{proof}
		In $G_3$, replace the largest selected weight by $a_r$ if necessary. Restoring the former weight to the remainder reduces $P$ by at most the increase in the selected maximum. The objective therefore does not decrease. After selecting $a_r$, removing $a_1,a_2$ leaves the coordinatewise largest possible remainder. Hence
		\[
		G_3=a_r+P(a_3,\ldots,a_{r-1}).
		\]
		Also $G_1=P(a_2,\ldots,a_r)$. If $r$ is odd, the terms of $G_1$ are $a_2,a_4,\ldots,a_{r-1}$ and those of $G_3$ are $a_3,a_5,\ldots,a_r$. If $r$ is even, the lists are $a_3,a_5,\ldots,a_{r-1}$ and $a_4,a_6,\ldots,a_r$. Termwise comparison proves $G_3\ge G_1$ for $r\ge3$.
		
		Put $\Gamma_2=\min_{|D|=2}\gamma(a\setminus D)$. For $k=2,4$, the expression in~\eqref{eq:G24} equals
		\[
		\left\lfloor\frac{S-\gamma(a\setminus D)}2\right\rfloor.
		\]
		For the second dominance, take any two-deletion remainder $z_1\le\cdots\le z_n$, $n=r-2\ge2$. If $n$ is even,~\eqref{eq:gap} partitions its gap into nonnegative differences $(z_2-z_1),(z_4-z_3),\ldots$. Delete both entries of one such pair; the other differences remain unchanged in the shorter even list. If $n$ is odd,~\eqref{eq:gap} consists of $z_1$ and the nonnegative differences $(z_3-z_2),(z_5-z_4),\ldots$; deleting one such pair preserves $z_1$ and all other differences. Such a pair exists for every $n\ge2$ (the odd case then has $n\ge3$). In both cases the four-deletion remainder has gap no larger than the chosen two-deletion remainder. Minimizing first over the original two deletions gives $\Gamma_4\le\Gamma_2$ and hence $G_4\ge G_2$. Theorem~\ref{thm:fourfamilies} now gives~\eqref{eq:sorteddiam}. For $r=3$, $G_3=a_3$ dominates $G_1$ and $G_2$: each pair half-sum is at most its larger entry. For $r=4$, $\Gamma_4=0$, so the formula reads $S+\max\{a_4,\lfloor S/2\rfloor\}$.
		
		For $r=1$, the only family is $G_1=0$, so~\eqref{eq:fourfamilies} gives diameter $S$. For $r=2$, we have $G_1=0$ and $G_2=\lfloor S/2\rfloor$, giving $\diam H_L(3)=S+\lfloor S/2\rfloor=\lfloor3S/2\rfloor$. All selections delete indexed entries, so repeated lengths affect neither the arguments nor the formulas.
	\end{proof}
	
	For $r=4$, the three-index expression is larger for $L=(1,1,1,10)$, and the four-index expression is larger for $L=(1,2,3,4)$.

	\begin{corollary}[Equal run lengths]\label{cor:uniform}
		If $L_i=\ell$ for every $i\in[r]$, then
		\[
		\diam H_L(r+1)=\ell\left\lfloor\frac{3r}{2}\right\rfloor.
		\]
	\end{corollary}
	\begin{proof}
		The cases $r\le3$ follow from Theorem~\ref{thm:sorted}. For $r\ge4$, the three-index expression in~\eqref{eq:sorteddiam} is $\ell(1+\lfloor(r-3)/2\rfloor)$. Every four-deletion remainder has gap $0$ when $r$ is even and $\ell$ when $r$ is odd. The second expression in~\eqref{eq:sorteddiam} is therefore $\ell\lfloor r/2\rfloor$ and is at least the first. Adding $S=r\ell$ gives the formula.
	\end{proof}
	For $\ell=1$, this recovers the classical star-graph diameter~\citep{akers1989}.

	\begin{corollary}[Sharp comparison with the whole-run maximum]\label{cor:sharpcomparison}
		Let $D_{\mathrm{whole}}$ be the maximum distance between whole-run vertices of $H_L(r+1)$, and put $L_{\max}=\max_{i\in[r]}L_i$. Then
		\[
		D_{\mathrm{whole}}\le \diam H_L(r+1)
		\le D_{\mathrm{whole}}+L_{\max}\le 2D_{\mathrm{whole}}.
		\]
		The factor $2$ is asymptotically sharp.
	\end{corollary}
	\begin{proof}
		The first inequality follows by restricting the endpoints to whole-run vertices. By Theorem~\ref{thm:expansion}, each vertex is at distance at most $\lfloor L_{\max}/2\rfloor$ from a whole-run vertex. The triangle inequality gives the middle bound, and Corollary~\ref{cor:normaldiam} gives $D_{\mathrm{whole}}\ge S\ge L_{\max}$. For $L=(1,1,t)$, Corollary~\ref{cor:normaldiam} and Theorem~\ref{thm:sorted} give $D_{\mathrm{whole}}=t+3$ and $\diam H_L(4)=2t+2$. The additive gap is $t-1$, and the ratio $(2t+2)/(t+3)$ tends to $2$ as $t\to\infty$.
	\end{proof}

	\begin{lemma}[Path-matching form of the four-deletion gap]\label{lem:pathmatching}
		Let $r\ge4$ and $a_1\le\cdots\le a_r$. Give consecutive vertices $i,i+1$ of a path the edge cost $a_{i+1}-a_i$. For a set of vertices $I$, let $\mathcal M_k(I)$ be the matchings of cardinality $k$ in the path induced by $I$ (a matching is a set of edges with disjoint endpoints). Then
		\begin{equation}\label{eq:matchinggap}
			\Gamma_4=\begin{cases}
				\displaystyle\min_{M\in\mathcal M_{(r-4)/2}([r])}
				\sum_{(i,i+1)\in M}(a_{i+1}-a_i), &r\ \text{even},\\[8pt]
				\displaystyle a_1+\min_{M\in\mathcal M_{(r-5)/2}(\{2,\ldots,r\})}
				\sum_{(i,i+1)\in M}(a_{i+1}-a_i), &r\ \text{odd}.
			\end{cases}
		\end{equation}
		The empty matching has cost zero.
	\end{lemma}
	\begin{proof}
		For an even-length retained list $z_1\le\cdots\le z_{2k}$, formula~\eqref{eq:gap} is the cost of pairing consecutive entries $(z_1,z_2),\ldots,(z_{2k-1},z_{2k})$. Each pair spans an interval in the original sorted list. These intervals have disjoint endpoints and are ordered from left to right. Replace each spanning pair by any original consecutive pair within its interval. The new pair costs no more, and the replacements remain disjoint. Conversely, retaining the endpoints of any $k$ disjoint consecutive edges makes~\eqref{eq:gap} equal their total cost. With $2k=r-4$, this proves the even case.
		
		For an odd-length retained list $z_1\le\cdots\le z_{2k+1}$, the gap is
		\[
		\gamma(z)=z_1+\sum_{j=1}^{k}(z_{2j+1}-z_{2j}).
		\]
		If the index of $a_1$ is not retained, replace the smallest retained entry by $a_1$. The remaining paired entries keep their order and costs, while the singleton term cannot increase. Hence an optimum can be chosen to retain $a_1$. Applying the even-case consecutive-edge argument to the other $r-5$ retained entries gives the lower bound by the displayed matching minimum. Conversely, retaining $a_1$ and the endpoints of any admissible matching gives an odd retained list with exactly the stated gap. This proves equality of the optimal values in both parities.
	\end{proof}
	
	Lemma~\ref{lem:pathmatching} expresses $\Gamma_4$ as a minimum matching cost. This is a $k$-cardinality assignment problem on a bipartite path~\citep{dellamico2001,rosenmann2022}. The alternating sum~\eqref{eq:gap} gives a direct recurrence.
	
	\subsection{Diameter algorithm and a diametral pair}\label{sec:algorithm}
	
	\begin{lemma}[Five-state recurrence]\label{lem:dp}
		Let $r\ge4$ and $n=r-4$. Define $F_t(d)$ as the minimum signed sum from the first $t$ entries after deleting exactly $d$ of them, where the $k$th retained entry has coefficient $(-1)^{n+k}$. Set $F_0(0)=0$ and all impossible states to $+\infty$. For $1\le t\le r$ and $0\le d\le4$, use
		\begin{equation}\label{eq:dp}
			F_t(d)=\min\left\{F_{t-1}(d-1),\quad
			F_{t-1}(d)+(-1)^{n+t-d}a_t\right\},
		\end{equation}
		omitting impossible states. Then $F_r(4)=\Gamma_4$.
	\end{lemma}
	\begin{proof}
		Deleting $a_t$ uses state $F_{t-1}(d-1)$; retaining it gives rank $t-d$ and the indicated coefficient. Future signs depend only on the state and target length $n$, so minimizing the partial sum at each state gives~\eqref{eq:dp} by induction. At $t=r$, $d=4$, the alternating sum equals the gap in~\eqref{eq:gap}.
	\end{proof}
	
	\Needspace{12\baselineskip}
	\begin{theorem}[Sorting complexity]\label{thm:main}
		Given positive binary lengths $L_1,\ldots,L_r$, the diameter of $H_L(r+1)$ and a compressed representation of a diametral pair can be computed using $O(r\log(r+1))$ integer additions, subtractions, comparisons, and divisions by two. For sorted input the operation count is $O(r)$. If $B$ is the largest input bit length, a bit-complexity upper bound is
		\[
		O\bigl(r\log(r+1)(B+\log(r+1))\bigr).
		\]
		The algorithm uses $O(r)$ integer or index entries, or $O(r(B+\log(r+1)))$ bits. The value-only dynamic program uses five integer states after sorting, in addition to the input and sorting storage.
	\end{theorem}
	\begin{proof}
		In Algorithm~\ref{alg:diameter}, sorting uses $O(r\log(r+1))$ comparisons. The subsequent scans, including the five-state recurrence, backtracking and pair construction, take $O(r)$ operations. All intermediate integers have magnitude $O(S)$, so the arithmetic and comparisons take $O(B+\log(r+1))$ bit operations each. The sorted input, predecessor choices and output permutation use $O(r)$ entries. The compressed pair encodes a permutation, two edge types, two branch bits and two coordinates in $O(r\log(r+1)+B)$ bits.
	\end{proof}

	\begin{algorithm}[!htb]
		\caption{Exact diameter and a compressed representation of a diametral pair}\label{alg:diameter}
		\small
		\begin{algorithmic}[1]
			\Require Positive indexed lengths $L_1,\ldots,L_r$
			\State Sort $(L_i,i)$ by length and then index, giving $(a_t,\pi_t)$ for $t=1,\ldots,r$.
			\State $S\gets\sum_i a_i$.
			\If{$r\le3$}
			\State Set $d_{\max}$ by Theorem~\ref{thm:sorted}.
			\State For $r=1$, set $(p,i,j,x,y)\gets(\id,1,1,0,L_1)$.
			\State For $r=2$, construct the pair by row $G_2$ with $i=\pi_1$, $j=\pi_2$.
			\State For $r=3$, construct it by row $G_3$ with $i=\pi_3$, $u=\pi_1$, $v=\pi_2$.
			\Else
			\State $C_3\gets a_r+P(a_3,\ldots,a_{r-1})$.
			\State Compute $F_r(4)$ by~\eqref{eq:dp}, recording predecessor choices.
			\State $C_4\gets\lfloor(S-F_r(4))/2\rfloor$.
			\State $d_{\max}\gets S+\max\{C_3,C_4\}$.
			\If{$C_3\ge C_4$}
			\State Use $G_3$ with $i=\pi_r$, $u=\pi_1$ and $v=\pi_2$.
			\Else
			\State Backtrack from $F_r(4)$ to obtain the four deleted positions $D$.
			\State Use $G_4$ on the original indices $\{\pi_t:t\in D\}$.
			\EndIf
			\State Construct the pair by Table~\ref{tab:construction}.
			\EndIf
			\State \Return $d_{\max}$ and $(p,i,j,x,y)$ with branch bits $(0,0)$.
		\end{algorithmic}
	\end{algorithm}
	
	\begin{table}[!htb]
		\centering\small
		\caption{Construction of a diametral pair from a maximizing family. All unspecified remaining symbols are paired in decreasing weight order; an odd remaining symbol is appended to the $0$ cycle.}\label{tab:construction}
		\begin{tabular}{@{}>{\raggedright\arraybackslash}p{17mm}>{\raggedright\arraybackslash}p{48mm}>{\raggedright\arraybackslash}p{43mm}@{}}
			\toprule
			Family & Core cycles & Coordinates \\
			\midrule
			$G_2$ & $(i\ j)$, with $a=L_i,b=L_j$ & $x=\lfloor a/2\rfloor$, $y=\lfloor b/2\rfloor$ \\
			$G_3$ & $(0\ u)$, $(i\ v)$; $a=L_i$ is the largest selected weight, $j=i$ & $x=y=\lfloor a/2\rfloor$ \\
			$G_4$ & $(i\ u)$, $(j\ v)$; choose pairs attaining~\eqref{eq:paritypairs} with $a=L_i\ge L_u$, $b=L_j\ge L_v$ & $x=\lfloor(a-L_u)/2\rfloor$, $y=\lfloor(b-L_v)/2\rfloor$ \\
			\bottomrule
		\end{tabular}
	\end{table}
	
	The map $t\mapsto\pi_t$ restores the original run indices. Expanding both vertices into words writes $2S$ indices. The input has $r$ lengths and describes a graph with $(r+1)!(1+S-r)$ vertices by Corollary~\ref{cor:graphcount}. Extracting the two run-length lists from $M$ ordered samples takes $O(M)$ time.

	Distances add across the two class factors in~\eqref{eq:product}. If each class has minimal capacity or one surplus term, each component's diameter is the sum of the diameters of its surplus factors. In the running example of Section~\ref{sec:prelim}, the negative factor has two isolated vertices and the positive factor is connected. By Theorem~\ref{thm:sorted}, both components have diameter $3+4+1+4=12$.

	\section{Computational verification and performance}\label{sec:verification}
	
	Online Resource~1 contains the verification code, generated instances, certificates and measurement records used in this section.

	\subsection{Graph enumeration and formula checks}
	All binary label sequences with both signs and $2\le M\le6$, with minimal or one-surplus capacity in each class, gave $456$ configurations. Integer-coefficient envelopes realized all $14{,}742$ activation words counted by Proposition~\ref{prop:count}. For seven small $H_L(r+1)$ graphs, all $516$ adjacent word pairs passed the facet LP check with a unit margin and an absolute tie residual below $10^{-9}$.

	We enumerated the words of Definition~\ref{def:wordgraph} and joined those differing at one sample. For $q=r+1$, $S\le7$ and $r\le4$, breadth-first search (BFS) on $98$ graphs confirmed~\eqref{eq:alldistance} on all $3{,}265{,}115$ unordered vertex pairs, including the diagonal, and Theorem~\ref{thm:sorted} on every diameter. For $q=r+2$, $S\le5$ and $r\le3$, BFS on $25$ graphs confirmed Theorem~\ref{thm:normaldistance} on all $19{,}110$ unordered whole-run pairs.

	For four further length vectors, BFS on the double-path expansions used the identity and interior vertices on its incident paths as orbit representatives. The greatest eccentricity among them is the diameter. Table~\ref{tab:diameters} compares whole-run maxima and full diameters, with graphs of up to $80{,}640$ vertices.

	\begin{table}[htbp]
		\centering\small
		\caption{Distances in selected graphs $H_L(r+1)$. The whole-run maximum is the greatest distance in the full graph between two whole-run vertices (Corollary~\ref{cor:normaldiam}). The last column gives the full graph diameter obtained by BFS.}\label{tab:diameters}
		
		\begin{tabular}{@{}lrrr@{}}
			\toprule
			$L$ & Vertices & Whole-run maximum & Full diameter\\
			\midrule
			$(1,4)$ & 24 & 6 & 7 \\
			$(1,1,3)$ & 72 & 6 & 8 \\
			$(2,2,2)$ & 96 & 8 & 8 \\
			$(1,1,2,2)$ & 360 & 9 & 9 \\
			$(1,2,3,4)$ & 840 & 14 & 15 \\
			$(1,1,100)$ & 2400 & 103 & 202 \\
			$(1,2,3,4,5,6)$ & 80640 & 30 & 31 \\
			\bottomrule
		\end{tabular}
		
	\end{table}
	
	The four-family and sorted formulas agreed on $1{,}715$ nondecreasing lists with $r\le7$ and lengths in $\{1,\ldots,6\}$. Enumeration, path matching and the five-state recurrence agreed on $2{,}947$ nondecreasing lists with $4\le r\le10$ and lengths in $\{1,\ldots,5\}$. Matching and the recurrence also agreed on $1{,}500$ random lists with up to $300$ runs.

	Integer-coordinate enumeration checked the endpoint formulas and their reversal invariance on $1{,}200$ expanded-edge pairs. BFS confirmed the distances of $1{,}624$ common-edge representations covering both orientations and all branch choices. The compressed pairs returned on $5{,}000$ lists with $1\le r\le100$ attained the computed diameter. Further checks used lengths of up to $4096$ bits.

	\subsection{Runtime and scaling}
	Table~\ref{tab:comparison} compares three methods on shuffled permutations of $1,\ldots,r$. Four-family enumeration computes each remaining pairing sum in constant time from parity prefix sums, for $O(r^4)$ integer operations. BFS includes graph construction and searches from orbit representatives. All methods agreed on the instances they shared.

 Seven fresh processes per input each timed a calibrated batch, excluding input generation and calibration. We report the median and interquartile range of their per-call times. Online Resource~1 records the full protocol and environment.

	\begin{table}[htbp]
		\centering\small
		\caption{Time per diameter computation in microseconds. Entries give the median (IQR) across seven processes. At $r=7$ the graph has $887{,}040$ vertices, above the BFS limit of $100{,}000$.}
		\label{tab:comparison}
		\begin{tabular}{@{}rrrr@{}}
			\toprule
			$r$ & Sorting algorithm & Four-family & BFS\\
			\midrule
			2 & 0.128 (0.0011) & 1.41 (0.023) & 7.69 (0.23) \\
			3 & 0.148 (0.00077) & 3.11 (0.041) & 78 (1.3) \\
			4 & 1.45 (0.013) & 6.72 (0.085) & 1050 (5.8) \\
			5 & 1.8 (0.014) & 14 (0.28) & 16700 (420) \\
			6 & 2.23 (0.016) & 26 (0.29) & 255000 (9200) \\
			7 & 2.62 (0.017) & 46.5 (0.47) & -- \\
			\bottomrule
		\end{tabular}
	\end{table}
	
	\newcommand{\distinctValueTime}{0.0492}
	\newcommand{\distinctWitnessTime}{0.1020}
	\newcommand{\distinctRSS}{49.7}
	\newcommand{\binaryFirstTime}{0.00044}
	\newcommand{\binaryLastTime}{0.00134}
	
\begin{figure}[!htbp]
		\centering
		\includegraphics[width=\linewidth]{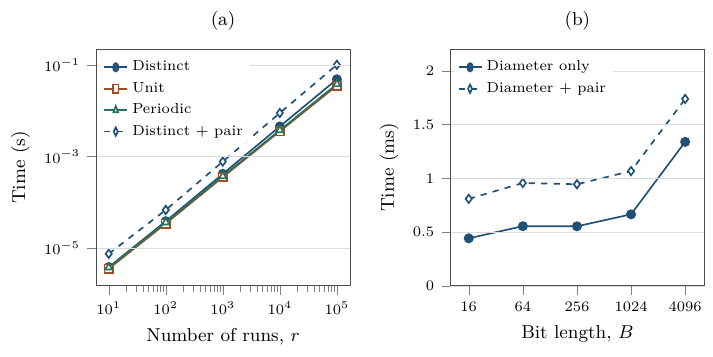}
		\caption{Median time per call across seven processes. (a) Diameter computation for three run-length families. The dashed curve for distinct lengths includes construction of a compressed diametral pair. (b) Diameter alone and diameter with a compressed pair for $r=1000$ runs of bit length $B$}\label{fig:performance}
	\end{figure}

	Figure~\ref{fig:performance}(a) uses $10$ to $100{,}000$ runs with distinct $1,\ldots,r$, unit, or periodic $1,2,3$ lengths, shuffling the distinct and periodic inputs. At $100{,}000$ distinct lengths, the diameter took $\fpeval{1000*\distinctValueTime}$~ms, and constructing the pair as well took $\fpeval{1000*\distinctWitnessTime}$~ms with \distinctRSS~MiB peak RSS. At $r=1000$, increasing the bit length from $16$ to $4096$ raised the median diameter time from $\fpeval{1000*\binaryFirstTime}$ to $\fpeval{1000*\binaryLastTime}$~ms (Fig.~\ref{fig:performance}(b)).

	\FloatBarrier
	\section{Conclusion}\label{sec:conclusion}
	The label runs determine strict feasibility and give a Cartesian-product description of the facet-adjacency graph. With surplus terms, the whole-run distances are attained by sequences of whole-run replacements. With one surplus term, the interior vertices of the expanded star graph can raise the full diameter to nearly twice the whole-run maximum.

	The four endpoint distances of two expanded edges are coupled by a relative permutation. Their joint structure reduces the full diameter to an optimization on the run lengths. The formula and its attaining pair can be computed in sorting time on an input of $r$ lengths specifying a graph with at least $(r+1)!$ vertices.

	With two or more surplus terms, several runs can split simultaneously. Computing arbitrary-vertex distances and the full diameter in this regime remains open.

	\section*{Statements and Declarations}
	\paragraph{Funding.}
	This work was supported by the National Natural Science Foundation of China (No.\ 12571082), the Natural Science Foundation of Jiangxi Province (No.\ 20232ACB201005), and the Natural Science Foundation of Shandong Province (No.\ ZR2024MA024).
	\paragraph{Competing interests.}
	The authors declare no competing interests.
	\paragraph{Author contributions.}
	Zhenyu Xu: Conceptualization, Methodology, Software, Validation, Formal analysis, Investigation, Visualization, Writing---original draft. Tingbin Cao: Conceptualization, Supervision, Funding acquisition, Writing---review and editing.

	\paragraph{Data and code availability.}
	Online Resource~1 (\texttt{ESM\_1.zip}) contains the Python implementation, independent graph and distance references, exact certificates, input-generation rules, measurement records, and reproduction instructions.

	\Needspace{8\baselineskip}
	\begingroup\small
	\renewcommand{\bibfont}{\small}
	\setlength{\bibsep}{3pt}

	\endgroup
\end{document}